\documentclass{article}
\title{Counterexample to the commutative equivalence conjecture for finite maximal codes}
\author{Clelia De Felice, Eugene Gilburg, Dominique Perrin,\\ Christophe Reutenauer}
\usepackage{amsmath,amscd}
\usepackage{amssymb}
\usepackage{theorem}

\usepackage{lineno}

\usepackage{tikz}
\usepackage{url}
\newtheorem{theorem}{Theorem}[section]
\newtheorem{proposition}[theorem]{Proposition}

\newtheorem{lemma}[theorem]{Lemma}

{\theorembodyfont{\rmfamily}%
  
   }
\newenvironment{proof}{\noindent\textit{Proof.}}
{\QED\vskip\theorempostskipamount}
\newenvironment{proofof}[1]{\noindent\textit{Proof \protect{#1}.}}
{\QED\vskip\theorempostskipamount}
\def\petitcarre{\vrule height4pt width 4pt depth0pt}
\def\QED{\relax\ifmmode\eqno{\hbox{\petitcarre}}\else{%
  \unskip\nobreak\hfil\penalty50\hskip2em\hbox{}\nobreak\hfil
  \petitcarre
  \parfillskip=0pt \finalhyphendemerits=0\par\smallskip}
  \fi}

  \def\u(#1){\underline{#1\!}\,}
  \def\U(#1){\underline{\underline{#1\!}\,}\!\,}

  \newcommand{\Z}{\mathbb{Z}}
  \newcommand{\N}{\mathbb{N}}

\begin{document}
\maketitle
\begin{abstract}
We give a counterexample to the commutative equivalence conjecture
asserting that every finite maximal code is commutatively equivalent to a prefix code.
\end{abstract}
\section{Introduction}
A well-known conjecture, formulated more than 60 years ago by Sch\"utzenberger asks whether every finite maximal code is \textit{commutatively prefix}, meaning that some rearrangement of the letters within each word produces a prefix code \cite{BerstelPerrinReutenauer2009,Schutzenberger1965}. This has an equivalent formulation in terms of the optimality of prefix codes with respect to a weight on codewords and a cost on letters \cite{perrin1977probleme}. We give a counterexample to this conjecture.

It is known, by a result of \cite{Schutzenberger1965b} that for every finite maximal code $X$ over the alphabet $A$, there is a polynomial $P\in\Z[A]$ such that the polynomial in commutative variables $\U(X)$ satisfies
\[
\U(X)-1=P(\U(A)-1).
\]
Moreover, $X$ is commutatively prefix if and only if $P$ has nonnegative coefficients.
To exhibit a counterexample to the conjecture, we construct a finite maximal code $X$ on the alphabet $A=\{a,b\}$ such that $P$
has some negative coefficients.

A finite maximal code $X$ over the alphabet $A$ is said to be \textit{positively factorizing} if the noncommutative polynomial
$\u(X)$ satisfies
\[
\u(X)-1=\u(P)(\u(A)-1)\u(Q)
\]
for some finite subsets $P,Q$ of words over $A$. It has been conjectured (factorization conjecture) that every finite maximal code is positively factorizing
(see \cite[p. 593]{BerstelPerrinReutenauer2009}). A positively factorizing code is also commutatively prefix \cite[Corollary 14.6.6]{BerstelPerrinReutenauer2009}. Therefore, our counterexample also proves that the factorization conjecture is false. (Note that a previous counterexample to the latter conjecture was given in \cite{Li2026}.)

\section{Preliminaries}
We recall some basic notions concerning codes (see \cite{BerstelPerrinReutenauer2009} for a more detailed presentation).

We denote by $A^*$ the free monoid on a finite alphabet $A$. We denote by $\varepsilon$ the empty word and let $A^+=A^*\setminus\{\varepsilon\}$.
For $X\subset A^*$, we denote by $X^*$ the submonoid generated by $X$.

For $X,Y\subset A^*$, we denote $XY^{-1}=\{u\in A^*\mid uY\cap X\ne\emptyset\}$.

A word $u$ is a \emph{proper prefix} of a word $v$ if $u$ is a prefix of $v$ and $u\ne v$.

For a set $A$ and a semiring $K$, we denote by $K\langle\langle A\rangle\rangle$ (resp. $K\langle A\rangle$) the semiring of $K$-series (resp. polynomials) in noncommuting variables from $A$ and coefficients in $K$,
and by $K[[A]]$ (resp. $K[A]$) the corresponding semiring of series (resp. polynomials) in commuting variables.
We will use here the semiring $K=\N$ and the ring $K=\Z$.

For a series $S\in K\langle\langle A\rangle\rangle$ and a word $w\in A^*$, we denote $(S,w)$ the coefficient of $w$ in $S$, also called its \emph{multiplicity}.
The \textit{constant term} of $S$ is the element $(S, \varepsilon)$ of $K$ and we say that $S$ is without constant term if $(S, \varepsilon) = 0$.
For two $\Z$-series $S,T$, we write $S\le T$ if $(S,w)\le(T,w)$ for every $w\in A^*$.
The \emph{support} of a series $S\in\Z\langle\langle A\rangle\rangle$ is the set of words $w\in A^*$ such that $(S,w)\ne 0$.

For a set $X\subset A^*$, we denote by $\u(X)$ the characteristic series of $X$, and by $\underline{\underline{X}}$
the image of $\u(X)$ in commuting variables.

For a $\Z$-series $S$ such that $(S,\varepsilon)=0$, we denote
\[
S^*=1+S+S^2+\cdots
\]
where $1$ is the characteristic series of $\{\varepsilon\}$.

Two sets $X,Y\subset A^*$ are \emph{commutatively equivalent} if $\underline{\underline{X}}=\underline{\underline{Y}}$.

A \emph{code} over the alphabet $A$ is a set $X\subset A^+$ such that every word in $X^*$ has a unique factorization into words of $X$. Equivalently, $X\subset A^+$ is a code if and only if
\[
\u(X)^*=\u(X^*)
\]
A \emph{Bernoulli distribution} $\pi$ on $A^*$ is a morphism $\pi\colon A^*\to[0,1]$
such that $\sum_{a\in A}\pi(a)=1$. It is \emph{positive} if  $\pi(a)>0$ for every $a\in A$.
If $X$ is a code over the alphabet $A$, then $\sum_{x\in X}\pi(x)\le 1$ \cite[Theorem 2.4.5]{BerstelPerrinReutenauer2009}.

A code $X$ over the alphabet $A$ is \emph{maximal} if it is not properly included in a code $Y$ over the same alphabet.
A finite code over the alphabet $A$ is maximal if and only $\sum_{x\in X}\pi(x)=1$ for every positive Bernoulli distribution on $A^*$
\cite[Theorem 2.5.16]{BerstelPerrinReutenauer2009}.

A \emph{prefix code} (resp.\ \emph{suffix code}) over the alphabet $A$ is a set $X \subset A^+$ containing no proper prefix (resp.\ suffix) of any of its elements.
A prefix (resp. suffix) code is a code.

A nonempty set $P$ is \emph{prefix-closed} if it contains all the prefixes of its words. Then $1+\u(P)(\u(A)-1)$ is the characteristic series of a prefix code $X$ and $P = A^* \setminus XA^*$
is the set of words having no prefix in $X$. Every prefix code is obtained in this way \cite[Proposition 3.1.6]{BerstelPerrinReutenauer2009}.
The symmetric statement holds for \emph{suffix-closed} sets and suffix codes.

A prefix (resp. suffix) code over the alphabet $A$ is \emph{maximal} if it is not properly included in another prefix (resp. suffix) code over the same alphabet.

A set $X\subset A^+$ is \emph{commutatively prefix} if there is a prefix code $Y$ commutatively equivalent to $X$.
The following is \cite[Theorem 14.6.4]{BerstelPerrinReutenauer2009}.
\begin{proposition}\label{commutativeEquivalencePrefix}
The following conditions are equivalent for a set $X\subset A^+$.
\begin{enumerate}
\item[\rm(i)] The set $X$ is commutatively prefix.
\item[\rm(ii)] The quotient $(1-\U(X))/(1-\U(A))$ has nonnegative coefficients.
\end{enumerate}
\end{proposition}

We recall the factorization theorem from \cite[Theorem 2]{Reutenauer1985} (see also \cite[Theorem 14.2.1, Theorem 14.2.4]{BerstelPerrinReutenauer2009}).
\begin{theorem}\label{theoremFactorization}
A series $W \in \N\langle A\rangle$ without constant term satisfies
\[W-1=P(\u(A)-1)Q,
\]
for some polynomials $P,Q\in\Z\langle A\rangle$ if and only if it is the characteristic polynomial
of a finite maximal code $X\subset A^+$.
\end{theorem}

\section{A counterexample to the commutative equivalence conjecture}\label{sectionCounter}
The following result is from \cite{Gilburg2026CEC}. It answers negatively a conjecture of Sch\"utzenberger (see \cite{BerstelPerrinReutenauer2009,Schutzenberger1965}). A counterexample for non maximal codes ahd been
given in \cite{Shor1983}.
\begin{theorem}\label{theoremNotCommutativelyPrefix}
The exists a finite finite maximal code which is not commutatively prefix.
\end{theorem}
We define sets $U,H,P$ of words over the alphabet $A=\{a,b\}$ by
\begin{align*}
U&=\{\varepsilon, a, b, aa,ab\}\\
H&=\{ba, bb, aab, aba, abb, bba, bbb, aabb, abba, abbb, baab, aaabb, abaab, aaaabb\}\\
P&=\{\varepsilon, ba, bb, aab, bab, baaaa, baaab, bbaab, bbbab, aabbab, babaab, babbab,\\
&\qquad baaaaba, baaaaaab, bbaabbab, baaaabaaab, baaaababab\}
\end{align*}
Set
\[
Q=\u(U)+(\u(H)-1)abbb.
\]
\begin{lemma}\label{lemmaCode}
The polynomial $1+\u(P)(\u(A)-1)Q$ is the characteristic polynomial of a finite maximal code $X$.
\end{lemma}
\begin{proof}
By Theorem~\ref{theoremFactorization}, we only need to prove that the polynomial $1+\u(P)(\u(A)-1)Q$ has nonnegative coefficients
and no constant term.
For this, we first note that the set $H\cup\{\varepsilon,a,b,ab\}$ is suffix-closed. Let $Z$ be the suffix code such that
\[
(\u(A)-1)(\u(H)+1+a+b+ab)=\u(Z)-1.
\]
Therefore, we have
\begin{align*}
(\u(A)-1)(\u(H)-1)&=(\u(A)-1)(\u(H)+1+a+b+ab)-(\u(A)-1)(1+a+b+ab)-\u(A)+1\\
&=\u(Z)-1-(aa+ba+bb+aab+bab)+1-a-b+1\\
&=1+\u(Y)-\u(D)
\end{align*}
with
\begin{align*}
D&=\{a, b, ba, bb, aab\}\\
Y&=Z\setminus\{aa,bab\}.
\end{align*}
Set $S=P(ab)^{-1}$ and $w=abbb$. We can now write
\begin{align}\nonumber
1+\u(P)(\u(A)-1)Q&=1+\u(P)(\u(A)-1)(\u(U)+(\u(H)-1)w)\\ \nonumber
&=1+\u(P)(\u(A)-1)\u(U) + \u(P)(\u(A)-1)(\u(H)-1)w\\ \nonumber
&=1+\u(P)(\u(A)-1)\u(U) + \u(P)(1+\u(Y)-\u(D))w \\
&=(1+\u(P)(\u(A)-1)\u(U)-\u(S)w)+(\u(S)+\u(P)+\u(P)\u(Y)-\u(P)\u(D))w.\label{eq2terms}
\end{align}
We will  show that the two terms of the right-hand side are nonnegative polynomials.

1. The set $U$ is suffix-closed and thus $(\u(A)-1)\u(U)=\u(L)-1$, where
\[
L=\{aaa,baa,ba,aab,bab,bb\}
\] is a suffix code. Thus
\[
1+\u(P)(\u(A)-1)\u(U)-\u(S)w=1+\u(P)(\u(L)-1)-\u(S)w
\]
An inspection of the list of words in $P$ shows that $P\subset L^*$ and that, considered as a set of words on the alphabet $L$,
the set $P$ is prefix-closed. Therefore $1+\u(P)(\u(L)-1)$ is a characteristic polynomial of a set.
Note that $S=(P\setminus \epsilon)(ab)^{-1}$; hence $Sw=Sabbb\subset (P\setminus\epsilon)bb$. Since
$(P\setminus\epsilon)bb \subset PL$ and
$(P\setminus\epsilon)bb \cap P =\emptyset$, we conclude that 
$Sw \subset PL$ and $Sw \cap P=\emptyset$.
Therefore, the first term is a characteristic polynomial.

2. Let us now consider the second term of \eqref{eq2terms}.
We have to show that
\begin{equation}
\u(P)\u(D)\le \u(S)+\u(P)+\u(P)\u(Y).\label{eqIneq}
\end{equation}
For this, we refer to Table~\ref{tablePD}.
For each row $p \in P$ and column $d \in D$, the entry is $S$ if $pd \in S$, and $v$ if $pd = p'v \in P(Y \cup \{\varepsilon\})$ with $p' \in P$ and $v \in Y \cup \{\varepsilon\}$. 
We leave it to the reader to verify that the table is indeed filled in this way, noting that
\begin{align*}
S &= \{a, b, baa, bba, bbb, aabb, baba, babb, baaaaa, bbaabb, \\
  &\quad\;\; baaaabaa, baaaabab\}, \\
K &= H \cup \{\varepsilon, a, b, ab\} \\
  &= \{\varepsilon, a, b, ab, ba, bb, aab, aba, abb, bba, bbb, aabb, \\
  &\quad\;\; abba, abbb, baab, \ldots \}, \\
Z &= AK \setminus K, \\
Y &= Z \setminus \{aa, bab\} \\
  &= \{aaab, aaba, baba, babb, bbba, bbbb, baabb, aabba, babba, \\
  &\quad\;\; aabbb, babbb, bbaab, baaabb, aabaab, babaab, aaaaabb, baaaabb\}.
\end{align*}

\begin{table}[hbt]
\centering
\[
\begin{array}{lccccc}
\hline
P & a & b & ba & bb & aab \\ \hline
\varepsilon & S & S & \varepsilon & \varepsilon & \varepsilon \\
ba & S & \varepsilon & S & S & \varepsilon \\
bb & S & S & bbba & bbbb & \varepsilon \\
aab & aaba & S & aabba & aabbb & aabaab \\
bab & baba & babb & babba & babbb & \varepsilon \\
baaaa & S & aaab & \varepsilon & baaaabb & \varepsilon \\
baaab & aaba & baaabb & aabba & aabbb & aabaab \\
bbaab & aaba & S & aabba & aabbb & aabaab \\
bbbab & baba & babb & babba & babbb & babaab \\ \hline
\end{array}
\]
\[
\begin{array}{lccccc}
\hline
P & a & b & ba & bb & aab \\ \hline
aabbab & baba & babb & babba & babbb & babaab \\
babaab & aaba & baabb & aabba & aabbb & aabaab \\
babbab & baba & babb & babba & babbb & babaab \\
baaaaba & S & S & baba & babb & \varepsilon \\
baaaaaab & aaba & aaaaabb & aabba & aabbb & aabaab \\
bbaabbab & baba & babb & babba & babbb & babaab \\
baaaabaaab & aaba & baaabb & aabba & aabbb & aabaab \\
baaaababab & baba & babb & babba & babbb & babaab \\ \hline
\end{array}
\]
\caption{Proving $\u(P)\u(D)\le \u(S)+\u(P)+\u(P)\u(Y)$.}\label{tablePD}
\end{table}

Since all entries of the table are filled, we have $PD\subset S\cup P\cup PY$.
Next, we claim that the only words with multiplicity greater than $1$ in the product $\u(P)\u(D)$ are $baba$ and $babb$. 
Indeed, if $pd = p'd'$ with $p, p' \in P$, $d, d' \in D$, and $d \neq d'$, 
then there exists $x \in DD^{-1} \setminus \{\varepsilon\}$ such that $P \cap P\{x\}^{-1} \neq \emptyset$.
Our claim follows by observing that $DD^{-1} \setminus \{\varepsilon\} = \{b, aa\}$, 
$P \cap Pb^{-1} = \{ba\}$, and $P \cap P(aa)^{-1} = \emptyset$.
Now, $(\u(P)\u(D), baba) = (\u(P)\u(D), babb) = 2$, and both $baba$ and $babb$ are in $S \cap PY$. This proves~\eqref{eqIneq}.
\end{proof}

In what follows, for $T \in \Z[A]$ and $w \in A^*$, we write $(T,w)$ for the coefficient of the commutative image of $w$ in $T$.

\begin{proofof}{of Theorem~\ref{theoremNotCommutativelyPrefix}}
By Lemma~\ref{lemmaCode}, we have
\begin{equation}
1-\u(X)=P(1-\u(A))Q = P(1-\u(A))(\u(U) + (\u(H) -1)ab^3)
\end{equation}
where $X$ is a finite maximal code. Therefore
\begin{equation}\label{eqFinale}
(1-\U(X))/(1-\U(A))=\U(P)\U(U)+(\U(P)\U(H)-\U(P))ab^3.
\end{equation}
We claim that the coefficient of $a^5 b^4$ in the right hand side is $-1$. 
Indeed, $((\U(P)\U(H)-\U(P))ab^3, a^5 b^4) = ((\U(P)\U(H)-\U(P)), a^4b)$.
The word $ba^4$ is the only element in its commutative class that belongs to $P$,
and thus $(\U(P),a^4b)=1$.
Every word of $H$ contains at least one $b$, the only word of $P$ without any $b$ is $\varepsilon$, and $H$ has no word in the commutative class of
$a^4b$. 
Therefore, $(\U(P)\U(H),a^4b)=0$. Finally a contribution to $a^5b^4$ from $\U(P) \U(U)$, with $U =\{\varepsilon, a, b, aa,ab\}$, 
would require a word in $P$ equivalent to one of
\[
a^5b^4, a^4b^4, a^5b^3, a^3b^4,a^4b^3
\]
None occurs.

We conclude that the left hand side of \eqref{eqFinale} has some negative coefficients. This proves that
$X$ is not commutatively prefix by Proposition~\ref{commutativeEquivalencePrefix}.
\end{proofof}

\section{Optimality of prefix codes}
The commutative equivalence conjecture
is equivalent to a conjecture on the optimality of prefix codes from \cite{Karp1961} (see also \cite{CarterGill1974} and \cite{BeaBerMar08}).
We develop this aspect below.

Let $X\subset A^+$ be a code over the alphabet $A$. A \emph{coding morphism} for $X$ is a
morphism $\alpha\colon B^*\to A^*$ such that its restriction to $B$ is a bijection onto $X$.
Let $\pi\colon B^*\to[0,1]$ be a Bernoulli distribution on $B^*$, called a \emph{weight}.
Let $\gamma\colon A^*\to \N$ be a morphism from $A^*$ into the additive monoid $\N$,  called a \emph{cost}.
The \emph{weighted cost}  of $X$ is
\[
W(X)=\sum_{b\in B}\pi(b)\gamma\circ\alpha(b).
\]
A code $X$ is \emph{optimal} with respect to $(\pi,\gamma)$ if its weighted cost is minimal
among all possible coding morphisms $\alpha\colon B^*\to A^*$.

Two commutatively equivalent codes admit the same weighted costs. Therefore, if an optimal code $X$
is commutatively prefix, there is a prefix code which is optimal. Thus, the commutative equivalence
conjecture implies the optimality of prefix codes, in the sense that an optimal code could always be chosen prefix.

Let us see what happens to the counterexample described in Section~\ref{sectionCounter}.

Consider the costs given by $\gamma(a)=1$ and $\gamma(b)=5$. Let $\rho$ be the real root of $z^5+z=1$.
Let $\alpha\colon B^*\to A^*$ be a coding morphism. Let $\pi$ be the weight defined by $\pi(c)=\rho^{\gamma(\alpha(c))}$
for $c\in B$. It is a weight because $\pi'\colon A^*\to[0,1]$ such that $\pi'(w)=\rho^{\gamma(w)}$ is a Bernoulli distribution.
Therefore $\sum_{x\in X}\pi'(x)=1$, which implies
\[
\sum_{c\in B}\pi(c)=\sum_{x\in X}\pi'(x)=1.
\]


It can be shown that the weighted cost of the code $X$ of Section~\ref{sectionCounter} 
for the above weight and cost, and the weighted cost of an optimal prefix code $Y$, are 
\begin{align*}
W(X)&=8.6707\cdots\\
W(Y)&=8.6709\cdots
\end{align*}
with a small advantage to the first one. This small advantage can be analyzed as follows.

Let $\alpha\colon B^* \to A^*$ be a coding morphism for the code $X$ of Section \ref{sectionCounter}.
We use the costs $\gamma$ and the weights $\pi$ defined above.

For a competing code $Y$ let $\ell_c$ be the cost assigned to $c$ and put $q_c = \rho^{\ell_c}$.
Then $\sum_{c} q_c \le 1$ by \cite[Theorem 2.4.5]{BerstelPerrinReutenauer2009}. Since $\log t \le t - 1$ for $t > 0$,
\[
(W (Y ) - W (X)) \log \rho =
\sum_c\pi(c) \log\frac{q_c}{\pi(c)}
\le
\sum_c(q_c -\pi(c)) \le 0.
\]
Thus $W (Y ) \ge W (X)$, with equality only if $q_c = \pi(c)$ for every $c$.

Let $N_k$ be the number of binary words of cost $k$ (with the cost defined above). Then $N_0=1$ and $N_k=N_{k-1}+N_{k-5}$
for $k\ge 1$ (with $N_k=0$ for $k<0$).
\begin{table}[hbt]
\[
\begin{array}{ccccccccccccccccccccccccccccccccccc}\hline
k&  0&1&2&3&4&5&6&7&8&9&10&11&12&13\\
N_k&1&1&1&1&1&2&3&4&5&6&8&11 &15&20\\ \hline
k  &14&15&16&17&18&19 &20 &21 &22 &23 &24 &25\\
N_k&26&34&45&60&80&106&140&185&245&325&431&571
\end{array}
\]
\caption{The numbers $N_k$ for $k\le 25$.}
\end{table}
This gives $N_{25}=571$.

Let now $f_X(z)=\sum_{x\in X}z^{\gamma(x)}$. 
A computation gives for $k\le 25$ the values of the coefficients
$f_k$ of $f_X(z) = \sum_{k \ge 1} f_k z^k$, shown in Table~\ref{tablefk}.
\begin{table}[hbt]
\[
\begin{array}{cccccccccccccccccccccccccc}\hline
k&  3&7&10&12&13&14&16&17&18&19&20&21&22&23&24&25\\ \hline
f_k&1&1&1 &2 &3 &3 &5 &3 &2 &3 &5 & 3&2 &3 &7 &8
\end{array}
\]
\caption{The coefficients $f_k$ for $k\le 25$.}\label{tablefk}

\end{table}

We find $\sum_{k\le 25}f_kN_{25-k}=572$. This makes impossible to obtain the sequence $f_k$ with a prefix code since $N_{25}=571$.

 \section{Use of AI}
 The above results were obtained using OpenAI GPT-6 Astra. The proofs have all been checked and reformulated by the authors.

\bibliographystyle{plain}
\bibliography{commutativeEquivalence}
\end{document}